\documentclass[final]{siamltex}

\usepackage{makeidx}         
\usepackage{graphicx}        
\usepackage{subcaption}                            
\usepackage{multicol}        
\usepackage{amsmath}
\usepackage{amssymb}
\usepackage{latexsym}
\usepackage{color}
\usepackage[latin1]{inputenc}

\newtheorem{remark}{Remark}[section]
\newtheorem{example}{Example}[section]

\def\e{{\varepsilon}}
\def\div{\mathop{\mathrm{div}}}
\def\r{{\rho}}
\def\R{{\mathbb{R}^N}}
\def\N{{\mathbb{N}}}
\def\O{{\Omega}}

\title{Local H\"older continuity of the gradient for a strongly degenerate $p$-Laplace problem}

\author{Peter  Kogut\thanks{Department of Mathematical Analysis and Optimization, Oles Honchar Dnipro National University, Gagarin av., 72, 49010 Dnipro,
Ukraine} ({\tt peter.i.kogut@gmail.com}) 
}

\begin{document}

\maketitle

\begin{abstract} 
For the weighted problem $-\mathrm{div}(\rho|\nabla u|^{p-2}\nabla u)+\alpha u=f$, $p\ge2$, with a Lipschitz weight $\rho\ge0$ and no Muckenhoupt condition, we show that the gradient of the variational solution is H\"older continuous on every compact set where $\rho\ge\gamma>0$ that keeps a distance $\kappa>0$ from $\partial\Omega$.  Using the truncation arguments, we also give existence and uniqueness of a weak solution, and an example showing that the weak variational solution does not necessary belong to $W^{1,1}(\Omega)$.
\end{abstract}

\begin{keywords}
 Weighted Sobolev spaces, degenerate elliptic equation, existence issues,  weak solutions
\end{keywords}

\begin{AMS}
35J70, 35J92, 35D30.
\end{AMS}

\pagestyle{myheadings} \thispagestyle{plain} \markboth{ P. Kogut} {Local H\"older continuity of the gradient for a degenerate $p$-Laplace problem}

\section{Introduction} 
\label{Sec 1}
The Dirichlet boundary value problem that we deal with in this article can be stated for smooth functions $u$  as follows:
\begin{gather}
	\label{0.1}
	-\div \left(\r(x)|\nabla u|^{p-2}\nabla u\right)+\alpha u= f\quad \text{ in }\quad \Omega,\\
	\label{0.2}
	y=0\quad\text{ on }\ \partial\Omega,
\end{gather}
where $\Omega$ is an open  bounded  subset of $\mathbb{R}^N$, $N\ge 1$, with $\partial\Omega\in C^{2,\delta}$ for some $\delta\in (0,1)$, 
$p$ is a real number such that $2\le p<\infty$, $\alpha>0$,  $f\in L^\infty(\Omega)$ is a given function, and $\rho:\Omega\to\mathbb{R}_{+}$ is a Lipschitz function such that $\rho(x)\ge 0$ in $\Omega$. Furthermore, it is permitted $\mathcal{L}^N\left\{x\in\Omega:\rho(x)=0\right\}\ne 0$.

The characteristic feature of this problem is that the quasi-linear elliptic equation \eqref{0.1} may admit a strong degeneration in its principal part. Moreover, in general, the operator $\mathcal{A}(u):=\div \left(\r(x)|\nabla u|^{p-2}\nabla u\right)+\alpha u$ 
provides an example of a non-linear, strongly degenerate, and non-coercive operator in divergence form. So, the existence result for the boundary value problem (BVP) \eqref{0.1}--\eqref{0.2} and the uniqueness of its solution remain, apparently, open questions, despite the  variational problem of interest in this paper being closely related to the study of the de-speckling of SAR images. For details, see the recent publications \cite{DAKOMA2025,Kogut2026}.

As no assumptions are made regarding the integrability of the reciprocal weight $1/\rho$, it is unclear whether this function belongs to some class of Muckenhoupt weights. Therefore, the classical approach and tools may not be applicable to the construction of the corresponding weighted Sobolev spaces (see, for instance, \cite{Turesson,Zh_98}). In view of this, we propose an alternative  interpretation of a weighted space. The issue is that the standard method of constructing weighted Sobolev spaces presumes that each their element $y$  has an integrable distributional gradient $\nabla y\in L^1(\Omega)$, which seems rather restrictive in the case of the given weight function $\rho$. In contrast to this, we develop  another approach which is based on the concept of the so-called weak $\r^{1/p}$-weighted gradient for $L^1(\Omega)$-functions. 
To do so, we make use of the following rule
\[
\left<\nabla^\r y,\varphi\right>=
-\int_\Omega y \left(\r^{1/p}\div\varphi +\left(\nabla \r^{1/p},\varphi\right)\right)\,dx,\quad \forall\,\varphi\in C^\infty_0(\Omega)
\]
provided $\r^{1/p}\in W^{1,\infty}(\Omega)$.

Allowing the weight function $\r(x)$ to be degenerate in $\Omega$,  we define the anisotropic space $W^{1,p}_\r(\Omega)$, $p\ge 2$, as the closure of the set $C^\infty_0(\Omega)$ with respect to the $\|\cdot\|_{\r,p}$-convergence, where
\begin{equation*}
	\|y\|_{\r,p}=\left(\int_\Omega \Big[ |y|^p+|\nabla^\r y|^p\Big]\,dx \right)^{1/p}.
\end{equation*}
So, $y\in W^{1,p}_\r(\Omega)$ if there exists a sequence $\left\{\varphi_k\right\}_{k\in\mathbb{N}}\subset C^\infty_0(\Omega)$
and a vector-valued function $v\in L^p(\Omega;\mathbb{R}^N)$ such that
\begin{equation*}
	\|\varphi_k-y\|_{L^p(\Omega)}\rightarrow 0\ \text{ and }\ 
	\|\r^{1/p}\nabla \varphi_k-v\|_{L^p(\Omega;\mathbb{R}^N)}\rightarrow 0
	\text{ as }\ k\to\infty.
\end{equation*}
In this case, we set $\nabla^\r y=v$. Moreover, if $\r$ does not vanish in a thin boundary layer of $\partial\Omega$, then it is easy to show that the standard Sobolev space $W^{1,p}_0(\Omega)$ can be viewed as a proper subspace of $W^{1,p}_\r(\Omega)$. At the same time, the weighted space $W^{1,p}_\r(\Omega)$ is essentially wider than the standard one, and the representation $\nabla ^{\r}y=\r^{1/p} \nabla y$ does not necessarily hold for all $y\in W^{1,p}_\r(\Omega)$ in the entire domain $\Omega$. 

In principle, this topic is not new in the literature. Apparently, Murthy and Stampacchia \cite{Murthy} were the first to provide a variational analysis of BVPs for degenerate elliptic equations, introducing weighted spaces associated with degenerate linear equations of the form  $-\div(A\nabla y)=f$ with $\lambda|\xi|^2\le (A\xi,\xi)\le \Lambda|\xi|^2$. They proved the existence and uniqueness of weak solutions under conditions of type $\lambda^{-1}\in L^s(\Omega)$ and $\Lambda\in L^t(\Omega)$ for some $s>1$ and $t\ge 1$. Later,  Fabes-Kenig-Serapioni \cite{Fabes1} proved weighted Sobolev and Poincaré inequalities, local H\"{o}lder continuity and the Harnack inequality for weak solutions  $-\div(\r\nabla y)=0$ with $\r\in\mathcal{A}_2$ (see also \cite{Chanillo,Chiarenza,Fabes2} for the further investigations in this field). 

In 1990s Zhikov \cite{Zh_95,Zh_98} showed that for a general weight $\rho$ the closure of $C^\infty_0(\Omega)$ (the so-called $H$-space) may be strictly smaller than the space of functions with finite weighted energy ($W$-space). This gap produces the Lavrentiev phenomenon and the non-uniqueness of weak solutions. This is absent when the weight is in $\mathcal{A}_p$. Simultaneously, Chiad\'{o} Piat-Serra Cassano \cite{Chiado} analyzed relaxation and $\Gamma$-limits of degenerate variational integrals under the condition $\r,\r^{-1}\in L^1_{loc}(\Omega)$ with the same $H/W$ distinction. The complete theory of weighted $p$-Laplace-type equations and the main achievements in the nonlinear potential theory can be found in the monographs \cite{Drabek,Heinonen,Kilpelainen,Kufner84,Kufner85,Turesson}. 

Studies on optimal control problems for degenerate quasi-linear elliptic equations with $L^1$-controls in the coefficients of the principal operator can be found in \cite{Buttazzo_Kogut,CUO_09,CUO_12,KK,Ko_Le_1,Ko_Le_2,Ko_Le_3}. In most cases, the typical  class of admissible controls, in the mentioned papers, has been taken the form
\[
R_{ad}=\left\{\rho\in L^1(\Omega):0\le\xi_1(x)\le \rho(x)\le \xi_2(x)\ \text{for a.a.}\ x\in\Omega\right\},
\]
where $\xi_1,\xi_2\in L^1(\Omega)$ and $\xi_1^{-1}\in L^1(\Omega)$. However, from a practical point of view,  the condition $\xi_1^{-1}\in L^1(\Omega)$ looks rather restrictive because it prescribes the possible location of the degenerate zone for optimal controls a priori. For this reason, it would be plausible to set $\xi_1\equiv 0$ and remove this obstacle from the definition of the set $R_{ad}$. However, in this case, we are dealing with a strongly  degenerate BVP. To  the best of our  knowledge, the existence issue and regularity of weak solutions  are still open questions. The main objective of this paper is therefore to address this issue and demonstrate that the local H\"{o}lder regularity of the gradient can be established on compact sets separated from the zero set of a Lipschitz weight under a suitable definition of the weak solution to the BVP \eqref{0.1}--\eqref{0.2}.

The paper is structured as follows. In Section~\ref{Sec_1} we give some preliminaries and introduce the main assumptions that will be used in the sequel. We also give the definition of the weighted Sobolev space when the weight function does not necessarily belong to some Muckenhoupt class, and discuss its main properties. Section~\ref{Sec_2} is devoted to the variational setting of the degenerate Dirichlet boundary value problem \eqref{0.1}--\eqref{0.2}. We also give in this section the example of the weak solution $u\in W^{1,p}_\r(\Omega)$ to \eqref{2.4} such that $u\not\in W^{1,1}_0(\Omega)$.   In Section~\ref{Sec_2a} we discuss the existence issue and uniqueness of the weak solution to the problem \eqref{0.1}--\eqref{0.2}. Since the standard coercivity property for the energy functional  
\[
J(u)=\frac{1}{p}\int_\Omega |\nabla^\r u|^p\, dx+\frac{\alpha}{2}\int_\Omega u^2\,dx - \int_\Omega fu\, dx,\quad\forall\,u\in W^{1,p}_\r(\Omega)
\]
is not evident for $p>2$ because of the quadratic term, we make use of the truncation arguments to prove the existence of the weak solutions.  We finalize the paper with Section~\ref{Sec_3}, where we establish the local H\"{o}lder continuity of gradients for the weak solutions of the Dirichlet problem \eqref{0.1}--\eqref{0.2}. We show that the well-known result of Libermann \cite{Lie91} and also DiBenedetto \cite{DiB83} and Tolksdorf \cite{Tol84}) can be extended to the new class of boundary value problems.    

\section{Methodology}
\label{Sec M}

This paper should be regarded as a natural continuation of the research initiated in our recent publications \cite{DAKOMA2025,Ivanchuk,Kogut2025}. Our primary motivation for investigating the class of boundary value problems considered here stems from PDE-based models for the denoising of radar satellite images. This class of models incorporates a weight function $\rho$, in the principal part of the elliptic operator,  that may degenerate on subsets of positive Lebesgue measure. Since these weight functions do not satisfy the condition
$1/\rho^{p/(p-1)}\in L^1(\Omega)$, 
the standard approach to studying the solvability of the boundary value problem \eqref{0.1}--\eqref{0.2} becomes inapplicable. This conventional framework  essentially relies on the theory of weighted Sobolev spaces \cite{Zh_98}. The aforementioned difficulty served as the starting point for the construction of new functional classes $W^{1,p}_\r(\Omega)$, in which the variational formulation of the original boundary value problem remains meaningful. It also led to the development of an appropriate concept of a weak solution to such problems.

As mensioned in the Introduction, these functional spaces are substantially broader than the classical Sobolev space $W_0^{1,1}(\Omega)$. This fact is illustrated by the examples presented in Sections~\ref{Sec_1} and \ref{Sec_3}. This circumstance necessitated a thorough investigation of the regularity properties of functions belonging to these spaces. It is sufficient to mention that, in general, the weighted gradient of a function $y\in W^{1,p}_\r(\Omega)$ does not coincide with the weak gradient $\nabla y$ in the sense of distributions.  For this reason, we focused primarily  on the H\"{o}lder continuity of the gradients of weak solutions to the boundary value problem under consideration. 
By employing arguments that, in several respects, are reminiscent of the now classical work of DiBenedetto \cite{DiB83}, we showed that this gradient continuity is inherently a local property that persists only outside the degeneracy region of the weight function $\rho(x)$. It is worth to emphasize that the validity of this result relies crucially on the Lipschitz continuity of the weight function $\rho$.

In light of these considerations, we would also like to emphasise that neither the central idea of the present work nor the technical arguments underlying the proofs of the main results were generated by artificial intelligence.  We used ChatGPT from time to time to improve the English. The results obtained here are intended to serve as a foundation for future investigations aimed at deriving necessary optimality conditions for control problems governed by the system \eqref{0.1}--\eqref{0.2}.


\section{The Weighted Space: Definition and the Main Properties}
\label{Sec_1}
Let $\Omega$ be an open  bounded  subset of $\mathbb{R}^N$, $N\ge 2$, with a Lipschitz boundary $\partial\Omega\in C^{0,1}$.  For any subset $E\subset\Omega$ we
denote by $\overline{E}$ its closure, and by $|E|$ its $N$-dimensional Lebesgue measure $\mathcal{L}^N(E)$. 

Let $C^\infty_0(\Omega)$ be the set of infinitely differentiable functions with compact supports in $\Omega$. For vectors $\xi\in\mathbb{R}^N$ and $\eta\in\mathbb{R}^N$, $\left(\xi,\eta\right)=\xi^t\eta$ denotes the standard vector inner product in $\mathbb{R}^N$, where $^t$ stands for the transpose operator. The norm $|\xi|$ is the Euclidean norm given by $|\xi|=\sqrt{(\xi,\xi)}$.

Let $p\ge 2$ and $\kappa>0$ be given values, and let $\rho:\Omega\to [0,\infty)$ be a weight function such that
\begin{equation}
	\label{1.1}
	\rho(x)\ge 0\ \text{ in }\ \Omega\setminus\overline{\Omega}_\kappa,\quad \rho(x)\ge \kappa\ \text{ in }\ \Omega_\kappa,\quad \text{ and }\ 
	\rho^{1/p}\in W^{1,\infty}(\Omega).
\end{equation}  
Here, $\Omega_\kappa:=\{x\in\Omega: \mathrm{dist}(x,\partial\Omega)<\kappa\}$ is a boundary layer, and we suppose that the parameter $\kappa>0$ is sufficiently small.

Then, by the Sobolev embedding theorem for $W^{1,\infty}(\Omega)$, one has the continuous embedding $W^{1,\infty}(\Omega)\hookrightarrow C^{0,1}(\overline{\Omega})$, where $C^{0,1}(\overline{\Omega})$ is the space of Lipschitz continuous functions on $\overline{\Omega}$ \cite{Evans_2010}. Hence, there exist two constants $C_{em}>0$ and $L>0$, depending on $\Omega$ and $N$, such that
\[
\|\rho\|_{C^{0,1}(\overline{\Omega})}\le C_{em}\|\rho\|_{W^{1,\infty}(\Omega)}\quad\text{and}\quad
|\rho(x)-\rho(y)|\le L|x-y|\ \forall\,x,y\in \overline{\Omega}.
\]

In what follows, we associate with the function $\rho:\Omega\to\mathbb{R}$ the following sets: 
\begin{equation}
	\label{1.2}
	\begin{split}
		\Lambda&:=\{x\in\Omega\setminus\overline{\Omega}_\kappa:\rho(x)=0\},\qquad U_c:=\{x\in\Omega:\rho(x)>c\},\\
		\O^\gamma&:=\left\{x\in\O\setminus\overline{\Omega}_\kappa:0\le\r(x)\le\gamma\right\},\quad M=\overline{\O\setminus\O^\gamma}.
	\end{split}
\end{equation}

In addition to \eqref{1.1}, we assume that $M\ne\emptyset$. So, the weight $\r$ may vanish on $\O^\gamma$, whereas it remains bounded below by $\gamma$ on $\left(\O\setminus\overline{\Omega}_\kappa\right)\setminus\O^\gamma$. It is also clear that the set $U_c$ is open for each $c>0$, and $\Omega\setminus\Lambda=\bigcup_{m\ge 1}U_{1/m}$. We do not make any other assumptions on the size of $\Lambda$ and Muckenhoupt conditions concerning $\rho$ \cite{Turesson}. So, in general, $\rho\not\in\mathcal{A}_r$ for any $r\ge 1$.

We say that a function $y\in L^p(\Omega)$ belongs to the weighted space $W^{1,p}_\rho(\Omega)$ if there are a sequence $\left\{\varphi_n\right\}_{n\in\mathbb{N}}\in C^\infty_0(\Omega)$ and a vector-function $v\in L^p(\Omega;\mathbb{R}^N)$ such that
\begin{equation}
	\label{1.3}
	\varphi_n\to y \text{ in } L^p(\Omega),\qquad \nabla^\rho\varphi_n:=\rho^{1/p}\nabla\varphi_n\to v \text{ in } L^p(\Omega;\mathbb{R}^N)\quad\text{as }\ n\to\infty
\end{equation}
with respect to the strong topologies of the indicated spaces. 

We then write down $\nabla^\rho y:=v$ and say that $\varphi_n\to y$ in $W^{1,p}_\rho(\Omega)$ and $\nabla^\rho y$ is an $\rho$-weighted gradient of the function $y$. The norm in $W^{1,p}_\rho(\Omega)$ can be defined as follows
\begin{equation}
	\label{1.3a}
	\|y\|_{W^{1,p}_\rho(\Omega)}=\big(\|y\|_{L^p(\Omega)}^p+\|\nabla^\rho y\|_{L^p(\Omega;\mathbb{R}^N)}^p\big)^{1/p}.
\end{equation}

Let us show that the $\rho$-weighted gradient $\nabla^\rho y$ is uniquly determined by $y$ and the weight function $\rho$. 

\begin{lemma}
	\label{Lemma 1.4}
	Let $y\in L^p(\Omega)$, and let $\r:\Omega\to\mathbb{R}_{+}$ be a weight functions with properties \eqref{1.1}. Let $\left\{\varphi_n\right\}_{n\in\mathbb{N}}\in C^\infty_0(\O)$ be a sequence satisfying condition \eqref{1.3}. Then the vector-valued function $v\in L^p(\Omega;\mathbb{R}^N)$ is unique and satisfies the variational equality
	\begin{equation}
		\label{1.5}
		\int_\Omega \left(\psi,v\right)\,dx=-
		\int_\Omega y \left(\r^{1/p}\div\psi +\left(\nabla \r^{1/p},\psi\right)\right)\,dx,\quad\forall\, \psi\in  C^\infty_0(\Omega;\mathbb{R}^N).
	\end{equation}  	
\end{lemma}
\begin{proof}
	Let $\psi\in C_0^\infty(\Omega;\mathbb{R}^N)$ be an arbitrary test function, and let $\left\{\varphi_n\right\}_{n\in\mathbb{N}}\in C^\infty_0(\Omega)$ be a given sequence with the properties mentioned above. Then $\r^{1/p}\psi\in W^{1,\infty}(\Omega;\mathbb{R}^N)$ has a compact support in $\Omega$, and $\mathrm{div}(\r^{1/p}\psi)=\r^{1/p}\mathrm{div}\,\psi+(\nabla \r^{1/p},\psi)$. Therefore, integrating by parts against $\varphi_n$ gives
	\[
	\int_\Omega(\psi,\r^{1/p}\nabla\varphi_n)\,dx=\int_\Omega(\r^{1/p}\psi,\nabla\varphi_n)\,dx=-\int_\Omega\varphi_n\Big(\r^{1/p}\,\mathrm{div}\,\psi+(\nabla \r^{1/p},\psi)\Big)\,dx.
	\]
	Since all factors multiplying $\varphi_n$ lie in $L^\infty(\Omega)\subset L^{q}(\Omega)$ with $q=p/(p-1)$, we may pass to the limit in this relation as $n\to\infty$. As a result, we obtain \eqref{1.5}. As for uniqueness of the limit function $v$, let us assume that there are two functions $v_1,v_2$ satisfying \eqref{1.5} for the same $y$. Then \eqref{1.5} implies that  $\int_\Omega(\psi,v_1-v_2)\,dx=0$ for all $\psi\in C_0^\infty(\Omega;\mathbb{R}^N)$. Hence, $v_1=v_2$ a.e. in $\Omega$.
\end{proof}

The following results reflect the most important properties of the weighted space $W^{1,p}_\r(\Omega)$.	
\begin{proposition}
	\label{Prop 1.5}
	For each weight function $\r:\Omega\to\mathbb{R}_{+}$ with properties \eqref{1.1}, $W^{1,p}_\r(\Omega)$ is a Banach space with respect to the norm \eqref{1.3a}.
\end{proposition}
\begin{proof}  
	Let $\left\{y_k\right\}_{k\in\mathbb{N}}$ be a Cauchy sequence in $W^{1,p}_\r(\Omega)$. Then for arbitrary $\e>0$ there exists a number $N_\e\in\mathbb{N}$ such that
	\begin{equation*}		
		\left(\int_\Omega \Big[ |y_n-y_m|^p+|\nabla^\r y_n-\nabla^\r y_m|^p\Big]\,dx\right)^{1/p}<\e, \quad\forall\,m,n>N_\e.
	\end{equation*}
	Hence, $\left\{y_k\right\}_{k\in\mathbb{N}}$ and  $\left\{\nabla^\r y_k\right\}_{k\in\mathbb{N}}$ are Cauchy sequences in $L^p(\Omega)$ and $L^p(\Omega;\mathbb{R}^N)$, respectively, which are complete spaces. Consequently, there
	exist $y\in L^p(\Omega)$ and $v\in L^p(\Omega;\mathbb{R}^N)$ such that
	\begin{gather*}
		y_k\rightarrow y\quad\text{strongly in }\ L^p(\Omega),\quad
		\nabla^\r y_k\rightarrow v\quad\text{strongly in }\ L^p(\Omega;\mathbb{R}^N). 
	\end{gather*}
	It remains to prove that $v=\nabla^\r y$. In view of \eqref{1.5}, we have
	\begin{equation}
		\label{1.5a}
		\int_{\Omega} \left(\varphi,\nabla^\r y_k\right)\,dx=-\int_\Omega y_k\left(\r^{1/p}\div\varphi+ \left(\nabla\r^{1/p},\varphi\right)\right)\,dx,\ \forall\,\varphi\in C^\infty_0(\Omega;\mathbb{R}^N).
	\end{equation}
	We can now pass to the limit in this identity. Indeed, for the left-hand side integral, we have, by using the H\"{o}lder inequality,	 
	\[
	\left|\int_{\Omega} \left(\varphi,\nabla^\r y_k\right)\,dx-
	\int_{\Omega} \left(\varphi,v\right)\,dx\right|\le
	\left\|\nabla^\r y_k-v\right\|_{L^p(\Omega;\mathbb{R}^N)} \|\varphi\|_{L^q(\Omega;\mathbb{R}^N)}\rightarrow 0,
	\]
	where $q=p/(p-1)$ is the conjugate of $p$.
	
	Setting $\Psi=\r^{1/p}\div\varphi+ \left(\nabla\r^{1/p},\varphi\right)$ and taking into account that $\Psi\in L^\infty(\Omega)$, we have
	\[
	\left|\int_\Omega y_k \Psi\,dx- \int_\Omega y \Psi\,dx\right|\le 
	\left\| y_k-y\right\|_{L^p(\Omega)} \|\Psi\|_{L^q(\Omega)}\rightarrow 0.
	\]	 
	Hence, 
	\[
	\int_\Omega \left(\varphi,v\right)\,dx=-\int_\Omega y\left(\r^{1/p}\div\varphi+ \left(\nabla\r^{1/p},\varphi\right)\right)\,dx,\ \forall\,\varphi\in C^\infty_0(\Omega;\mathbb{R}^N),
	\]	 
	which proves that $v=\nabla^\r y$ in the sense of distributions.
\end{proof}

\begin{proposition}
	\label{Prop 1.6}
	The space $W^{1,p}_\r(\Omega)$ is separable and reflexive for $2\le p<\infty$ provided the weight function $\r:\Omega\to\mathbb{R}_{+}$ satisfies properties \eqref{1.1}.
\end{proposition}
\begin{proof}
	Let us consider the map
	\[
	T:y\in W^{1,p}_\r(\Omega) \mapsto T(y)\in \left[L^p(\Omega)\right]^{N+1}
	\]
	defined by $T(y)=\left(y,\nabla^\r y\right)\in L^p(\Omega)\times \left[L^p(\Omega;\R)\right]$. 
	Since the well-known inequality
	\[
	\sum_{i=1}^m a_i^p\le\left(\sum_{i=1}^m a_i\right)^p\le m^{p-1}\sum_{i=1}^m a_i^p,\ \forall\,a_i\in\mathbb{R}, \ p\in(1,\infty),\ m\ge 1,
	\]
	implies the equivalence of the norm \eqref{1.3a} and
	$
	\|y\|_{\r,p}=\|y\|_{L^p(\Omega)}+\|\nabla^\r y\|_{L^p(\Omega;\mathbb{R}^N)}$, 
	it follows that
	$
	\|T(y)\|_{\left[L^p(\Omega)\right]^{N+1}}=\|y\|_{W^{1,p}_\r(\Omega)}$. 
	Hence, $T$ is an isometry  onto a closed subspace, and, therefore, $T\left(W^{1,p}_\r(\Omega)\right)$ is a closed subset of $\left[L^p(\Omega)\right]^{N+1}$. Since the space $\left[L^p(\Omega)\right]^{N+1}$ is separable for $1\le p<\infty$ and reflexive for $1<p<\infty$, and any closed subspace of a separable and reflexive Banach space is separable and reflexive too, we arrive at the announced property. 
\end{proof}

The next portion of results reveals some special properties of the $\r$-weighted gradients for $y\in W^{1,p}_\r(\Omega)$. 

\begin{lemma}
	\label{Lemma 1.7}
	Let $\r:\Omega\to\mathbb{R}_{+}$ be a weight functions with properties \eqref{1.1}. Let $y\in W^{1,p}_\r(\Omega)$ and $\left\{\varphi_n\right\}_{n\in\mathbb{N}}\in C^\infty_0(\Omega)$ be a sequence such that $\varphi_n\rightarrow y$ in $W^{1,p}_\r(\Omega)$. Then
	\begin{enumerate}
		\item[(i)] For every $c>0$, we have: 
		\[
		y\in W^{1,p}(U_c),\ \varphi_n\rightarrow y\ \text{  in }\ W^{1,p}(U_c),\ \text{ and }\ \nabla^\r y=\r^{1/p}\nabla y\ \text { a.e. in $U_c$};
		\]
		
		\item[(ii)] $\nabla^\r y=0$ a.e. in $\Lambda$.
	\end{enumerate}
\end{lemma}
\begin{proof}
	(i) Since $\rho^{-1/p}(x)\le c^{-1/p}$ for all $x\in U_c$, it follows that
	\[
	\|\nabla\varphi_n-\nabla\varphi_m\|_{L^p(U_c)}\le c^{-1/p}\|\rho^{1/p}\nabla\varphi_n-\rho^{1/p}\nabla\varphi_m\|_{L^p(\Omega)}\to 0.
	\]
	Hence, there exists a vector-valued function $g\in L^p(U_c;\R)$  such that $\nabla\varphi_n\to g$ as $n\to\infty$. For an arbitrary test function $\psi\in C_0^\infty(U_c;\R)$, we have
	\[
	\int_{U_c}\varphi_n\div\,\psi\,dx=-\int_{U_c}(\nabla\varphi_n,\psi)\,dx,\quad\forall\,n\in\mathbb{N}.
	\]
	Passing in this relation to the limit, we obtain $\int_{U_c} y\div\,\psi\,dx=-\int_{U_c}(g,\psi)\,dx$, i.e. $g$ is the distributional gradient of $y$ on $U_c$. Hence, $y\in W^{1,p}(U_c)$ and $\varphi_n\to y$ in $W^{1,p}(U_c)$. Since $\rho^{1/p}\in L^\infty(\Omega)$, it follows that $\rho^{1/p}\nabla\varphi_n\to\rho^{1/p}\nabla y$ in $L^p(U_c;\R)$. However, in view of the initial assumptions, the same sequence converges to $\nabla^\r y$ in $L^p(\Omega;\R)$. Hence,  we have the identity $\nabla^\r y=\r^{1/p}\nabla y$ on $U_c$.
	
	To prove the property (ii), it is enough to notice that
	$\rho^{1/p}\nabla\varphi_n=0$ on $\Lambda$ for every $n$. Since $\rho^{1/p}\nabla\varphi_n\rightarrow \nabla^\r y$ strongly in $L^p(\Omega;\R)$, it follows that, passing to a subsequence if necessary, we have a pointwise convergence $\rho^{1/p}\nabla\varphi_n(x)\to \nabla^\r y(x)$ for a.a. $x\in\Lambda$. So, $\nabla^\r y=0$ a.e.\ on $\Lambda$. 
\end{proof}

\begin{remark}
	\label{Rem 1.7}
	As immediately follows from this lemma, if $y\in W^{1,p}_\r(\Omega)$, then we have the representation  
	$$ 
	\nabla^\r y=\mathbf1_{\Omega\setminus\Lambda_\r}\, \rho^{1/p}\nabla y\quad \text{a.e. in }\ \Omega, 
	$$
	where $\nabla y$ is the gradient of $y\in W^{1,p}_{\rm loc}(\Omega\setminus\Lambda)$. However, in general,  $\nabla y$ is not the distributional gradient of $y$ on $\Omega$, i.e. $y\not\in W^{1,1}_0(\Omega)$.
\end{remark}    

To illustrate this point, we give the following example.
\begin{example}
	\label{Ex 1.7}
	Let $\Omega$ be an open ball $B_{3\eta}(0)\subset\R$ centered at the origin with radius $R=3\eta$.  We define the weight function $\rho\in C^{\infty}(\Omega)$ as follows
	\begin{gather*}
		\rho(x)=0,\ \ \forall\, x\in \overline{B_\eta(0)};\quad
		\rho(x)=1,\ \forall\,x\in \Omega\setminus B_{2\eta}(0);\quad
		0<\rho(x)\le 1\ \text{ in }\  \overline{B_{2\eta}(0)}\setminus \overline{B_\eta(0)}.
	\end{gather*}
	Then properties \eqref{1.1} hold true with $\kappa=\eta$.
	
	Let $f\in W^{1,p}_0(\Omega)$, $p\ge 2$ be a given function, and let $y(x)=f(x)+\chi_{B_\eta(0)}(x)$, where $\chi_{B_\eta(0)}$ is the characteristic function of the open ball $B_\eta(0)$. It is clear now that $y\in L^1(\Omega)$ and $y\in W^{1,p}(\Omega\setminus \overline{B_\eta(0)})$ with zero trace along the boundary $\partial\Omega$. However, $y\not\in W^{1,1}(\Omega)$ and moreover, we see that 
	$$
	\nabla y=\nabla f+
	\nabla \chi_{B_\eta(0)}=\nabla f-\nu \delta_{\chi_{B_\eta(0)}},
	$$ 
	where $\delta_{\chi_{B_\eta(0)}}$ is the surface delta measure (i.e., it is the Dirac delta concentrated on the sphere). So, $y(x):=f+\chi_{B_\eta(0)}(x)$ is a function of bounded variation, $y\in BV(\Omega)$. 
	
	Let us show that $y\in W^{1,p}_\r(\Omega)$. Indeed, fixing a test function $\varphi\in C^\infty_0(\Omega;\mathbb{R}^N)$ and using the Gauss-Green formula, we get
	\begin{align*}
		\int_\Omega y \rho^{1/p}& \div\varphi\,dx=
		\int_\Omega f \rho^{1/p} \div\varphi\,dx+
		\int_{B_\eta(0)} \rho^{1/p} \div\varphi\,dx\\
		&=-\int_\Omega \left(\nabla(\rho^{1/p} f),\varphi\right)\,dx+
		\int_{\partial B_\eta(0)}\left(\varphi,\frac{x}{|x|}\right)\rho^{1/p}\,d\mathcal H^{N-1}
		-\int_{B_\eta(0)} \left(\nabla\rho^{1/p}, \varphi\right)\,dx.
	\end{align*}
	Since $\rho(x)=0$ for all $x\in\partial B_\eta(0)$, it follws that
	\begin{align}
		\notag
		\int_\Omega y \rho^{1/p} \div\varphi\,dx&=
		-\int_\Omega \left(\nabla(\rho^{1/p} f),\varphi\right)\,dx
		-\int_{B_\eta(0)} \left(\nabla\rho^{1/p}, \varphi\right)\,dx\\
		\notag
		&=-\int_\Omega \left(\nabla(\rho^{1/p} f),\varphi\right)\,dx-\int_\Omega \chi_{B_\eta(0)}\left(\nabla\rho^{1/p}, \varphi\right)\,dx\\
		&=-\int_\Omega \left(\rho^{1/p} \nabla f,\varphi\right)\,dx-
		\int_\Omega y\left(\nabla\rho^{1/p}, \varphi\right)\,dx.
		\label{1.7}
	\end{align}
	Then, the representation \eqref{1.5a} implies
	\begin{multline*}
		\int_{\Omega} \left(\varphi,\nabla^\r y\right)\,dx:=
		\int_\Omega y \rho^{1/p} \div\varphi\,dx+\int_\Omega y\left(\nabla\rho^{1/p}, \varphi\right)\,dx\\
		\stackrel{\text{by \eqref{1.7}}}{=}
		\int_\Omega \left(\rho^{1/p} \nabla f,\varphi\right)\,dx,\ \forall\, \varphi\in C^\infty_0(\Omega;\mathbb{R}^N).
	\end{multline*}
	Hence,  
	$$
	\nabla^\r y(x)=\rho(x) \nabla f(x)\quad\text{for a.e.}\ x\in \Omega
	$$
	by the fundamental lemma of the calculus of variations.
	Since $y\in L^p(\Omega$), $y$ has zero trace on $\partial\Omega$, and $\r\in L^\infty(\Omega)$, it follows that $\nabla^\r y\in L^p(\Omega;\mathbb{R}^N)$ and, therefore, $y\in W^{1,p}_\r(\Omega)$.
\end{example}

\begin{remark}
	\label{Rem 1.8}
	Let $u\in W^{1,p}_\r(\Omega)$ and let $\chi\in C^\infty(\overline{\Omega})$ be a smooth function such that $\chi=1$ near $\partial\Omega$ and vanishes outside $\Omega_\kappa$. Then $v:=\chi u$ belongs to both $W^{1,p}_\r(\Omega)$ and $W^{1,p}_0(\Omega)$. Hence, $u$ has zero trace on $\partial\Omega$.
\end{remark}

The following result shows that the trancation procedure in its application to the elements of $W^{1,p}_\r(\Omega)$ preserves the main functional properties of these functions.

\begin{lemma}
	\label{Lemma 1.8}
	Let $\r:\Omega\to\mathbb{R}_{+}$ be a weight functions satisfying conditions \eqref{1.1}. 
	Then, for any $y\in W^{1,p}_\r(\Omega)$ and for $k\ge0$, the truncation $T_ky:=\max\{-k,\min\{k,y\}\}$ belongs to $W^{1,p}_\r(\Omega)$, with $\nabla^\r T_ky=\mathbf 1_{\{|y|<k\}}\nabla^\r y$ and $\|T_ky\|_{W^{1,p}_\r(\Omega)}\le\|y\|_{W^{1,p}_\r(\Omega)}$.
\end{lemma}	
\begin{proof}
	We divide the proof onto five steps.\\
	\vspace{1ex}
	Step~1. (The case of smooth functions).  Let $\varphi\in C_0^\infty(\Omega)$. We set 
	$$
	\psi:=(\varphi-k)^+=
	\left\{
	\begin{array}{ll}
		\varphi,& \text{ on }\ \left\{x\in\Omega: \varphi(x)>k\right\},\\
		0, & \text{ on }\ \left\{x\in\Omega: \varphi(x)\le k\right\}.
	\end{array}
	\right.
	$$ 
	Since $k\ge0$, it follows that $\psi$ is Lipschitz continuous  with $\mathrm{supp}\,\psi\subset\mathrm{supp}\,\varphi\Subset\Omega$. Then, by the chain rule (see Gilbarg--Trudinger~\cite[Lemma~7.6]{GT}), we have $\nabla\psi=\mathbf 1_{\{\varphi>k\}}\nabla\varphi$ a.e. in $\Omega$. Hence, $\psi\in W^{1,p}(\Omega)$. Further, we define the sequence $\left\{\psi_\e\right\}_{\e\to 0}\subset C^\infty_0(\Omega)$ through the mollification of $\psi$, i.e., $\psi_\e:=\psi*\eta_\varepsilon$. Then 
	$$
	\psi_\e\rightarrow\psi\ \text{ strongly in }\ L^p(\Omega)\quad\text{and}\quad
	\r^{1/p}\nabla\psi_\e\rightarrow\r^{1/p}\nabla\psi\ \text{ strongly in }\  L^p(\Omega;\R) 
	$$
	as $\e\to 0$. Therefore, passing to the limit in the equality
	\[
	\int_{\Omega} \left(v,\r^{1/p}\nabla\psi_\e\right)\,dx=-\int_\Omega \psi_\e\left(\r^{1/p}\div v+ \left(\nabla\r^{1/p},v\right)\right)\,dx,\ \forall\,v\in C^\infty_0(\Omega;\R),
	\]
	we obtain
	\[
	\left(v,\r^{1/p}\mathbf 1_{\{\varphi>k\}}\nabla\varphi\right)\,dx=-\int_\Omega (\varphi-k)^+\left(\r^{1/p}\div v+ \left(\nabla\r^{1/p},v\right)\right)\,dx.
	\]
	Hence, $\psi\in W^{1,p}_\r(\Omega)$ with $\nabla^\r\psi=\rho^{1/p}\mathbf 1_{\{\varphi>k\}}\nabla\varphi$ and $\|\psi\|_{W^{1,p}_\r(\Omega)}\le\|\varphi\|_{W^{1,p}_\r(\Omega)}$.
	\vspace{1ex}
	
	Step~2. (A weak limit of smooth functions) Let $\left\{\varphi_n\right\}_{n\in\N}\subset C^\infty_0(\Omega)$ be a sequence such that $\varphi_n\to y$ in $W^{1,p}_\r(\Omega)$. For each $n\in\N$, we set $\psi_n:=(\varphi_n-k)^+$. Then, as follows from the previous step, $\nabla^\r\psi_n=\rho^{1/p}\mathbf 1_{\{\varphi>k\}}\nabla\varphi_n$, and the sequence $\left\{J\psi_n:=\left(\psi_n,\nabla^\r\psi_n\right)\right\}_{n\in\N}$ is bounded in the reflexive space $L^p(\Omega)\times L^p(\Omega;\R)$. Therefore there exists a subsequence of $\left\{J\psi_n\right\}_{n\in\N}$, still denoted by the same index, and a function $G\in L^p(\Omega;\R)$ such that $J\psi_n\rightharpoonup(\psi,G)$ weakly in $L^p(\Omega)\times L^p(\Omega;\R)$, where $\psi=(y-k)^+$. In fact, due to the properties of $\left\{\varphi_n\right\}_{n\in\N}\subset C^\infty_0(\Omega)$, we have: $\psi_n\to\psi=(y-k)^+$ strongly in $L^p(\Omega)$ because $|a^+-b^+|\le|a-b|$. Since the subspace $J(W^{1,p}_\r(\Omega))$ is closed and convex in $L^p(\Omega)\times L^p(\Omega;\R)$, it follows from Mazur's theorem that this set is weakly closed. Hence, $\psi=(y-k)^+\in W^{1,p}_\r(\Omega)$ and $\nabla^\r(y-k)^+=G$.
	\vspace{1ex}
	
	Step~3. (Identification of $G$ on the set $\Lambda$).  Since  $\psi_n:=(\varphi_n-k)^+$, by Step~1 we have $\nabla^\r\psi_n= \rho^{1/p}\mathbf 1_{\{\varphi>k\}}\nabla\varphi_n$. Hence, 	 $\nabla^\r\psi_n=0$ on $\Lambda$ for each $n\in\N$. Then, in view of the weak convergence $\nabla^\r\psi_n\rightharpoonup G$ in $L^p(\Omega;\R)$, we have
	\[
	\lim_{n\to\infty}\int_\Omega \left(\nabla^\r\psi_n,v\right)\,dx =
	\int_\Omega \left(G,v\right)\,dx,\quad\forall\, v\in L^q(\Omega;\R),\ q=p/(p-1).
	\]
	Setting $v=\mathbf 1_\Lambda\,f$ with an arbitrary $f\in L^q(\Omega;\R)$, we obtain
	\[
	0=\lim_{n\to\infty}\int_\Omega \left(\nabla^\r\psi_n,f\right)\mathbf 1_\Lambda\,dx =
	\int_\Omega \left(G,f\right)\mathbf 1_\Lambda\,dx,\quad\forall\, f\in L^q(\Omega;\R).
	\]
	Hence, $G=0$ a.e on $\Lambda$. On the other hand, $\mathbf 1_{\{y>k\}}\nabla^\r y=0$ a.e.\ on $\Lambda$ by Lemma~\ref{Lemma 1.7}(ii). Thus, $G=\mathbf 1_{\{y>k\}}\nabla^\r y$ a.e.\ on $\Lambda$. 
	
	Step~4. (Identification of $G$ on the set $U_c$). Let $c>0$ be given. Let $\left\{\varphi_n\right\}_{n\in\N}\subset C^\infty_0(\Omega)$ be a sequence such that $\varphi_n\to y$ in $W^{1,p}_\r(\Omega)$. Then $\varphi_n\rightarrow y$ in $W^{1,p}(U_c)$  and $\nabla^\r y=\r^{1/p}\nabla y$ a.e. in $U_c$ by Lemma~\ref{Lemma 1.7}(i). Hence, the sequence $\left\{\psi_n:=(\varphi_n-k)^+\right\}_{n\in\N}$ is bounded in $W^{1,p}(U_c)$ and strongly converges to $(y-k)^+$ in $L^p(U_c)$ (see Step~2). Therefore, 	
	$\nabla\psi_n\rightharpoonup\nabla(y-k)^+=\mathbf 1_{\{y>k\}}\nabla y$ weakly in $L^p(U_c;\R)$. From this and boundedness of $\r^{1/p}$, we deduce that $\nabla^\r\psi_n=\rho^{1/p}\nabla\psi_n\rightharpoonup\mathbf 1_{\{y>k\}}\rho^{1/p}\nabla y=\mathbf 1_{\{y>k\}}\nabla^\r y$ weakly in $L^p(U_c;\R)$. 	 
	Thus, $G=\mathbf 1_{\{y>k\}}\nabla^\r y$ a.e.\ in $U_{1/m}$ for every $m$, and hence in $\Omega\setminus\Lambda$. Taking into account the result at the Step~3, we finally obtain:
	\begin{equation}
		\label{1.9}
		\text{If }\ y\in W^{1,p}_\r(\Omega),\ \text{then }\ 
		(y-k)^+\in W^{1,p}_\r(\Omega)\ \text{and}\ 
		\nabla^\r (y-k)^+ = \mathbf 1_{\{y>k\}}\nabla^\r y\ \text{a.e. in}\ \Omega
	\end{equation}
	for any $k\ge 0$. 
	
	Step~5. (Truncation $T_k y$). Since $\min\{k,y\}=y-(y-k)^+$, we can represent the truncation operator $T_k$ as follows 
	$$
	T_ky=\min\{k,y\}+(-\min\{k,y\}-k)^+,\quad\forall\,k\ge 0.
	$$
	As a result (see Step~4), we obtain
	\begin{gather*}
		T_ky:=\max\{-k,\min\{k,y\}\}\in W^{1,p}_\r(\Omega),\quad\forall\,y\in W^{1,p}_\r(\Omega),\\
		\nabla^\r T_ky=\mathbf 1_{\{|y|<k\}}\nabla^\r y\ \text{ and }\ \|T_ky\|_{W^{1,p}_\r(\Omega)}\le
		\|y\|_{W^{1,p}_\r(\Omega)}.
	\end{gather*}
\end{proof}

At the end of this section, we make use of the following observation concerning the class of $\mathcal{A}_r$-weights that was introduced by B.~Muckenhoupt in \cite{Muck}. We recall that a function $a:\R\to\mathbb{R}_{+}$ is said to be an $A_r$-weight with $r\ge 1$, if there exists a positive constant $C$ such that, for every ball $B\subset\mathbb{R}^N$,
\[
\left(\frac{1}{|B|}\int_{B} a(x)\,dx\right)\left(\frac{1}{|B|}\int_{B} a^{-1/(r-1)}(x)\,dx\right)^{r-1}\le C,\quad p>1.
\]

A typical representative of the $\mathcal{A}_2$ class is the weight function $a(x)=|x|$ for $N\ge 2$. It is easy to check that in this case $a\in W^{1,\infty}(\Omega)$  with $\Omega=B_R(0)\subset\R$. However, setting $\rho(x)=|x|^p_{\mathbb{R}^N}$ with $p\ge 2$, we see that
\[
|\nabla\rho|=p|x|^{p-1}\ \text{ and }\ 
\int_{B_R(0)} \frac{1}{p|x|^{p-1}}\,dx=\frac{\omega_{N-1}}{p}\int_0^R s^{N-p}\,ds
\]
where $\omega_{N-1}$ is the surface measure of the unit sphere $S^{N-1}$. Since this integral converges if only $2\le p<N+1$, it follows that $\r\not\in\mathcal{A}_r$ for $r\ge 2$ whenever $p\ge N+1$.  Thus, the set of weight functions $\r:\O\to\mathbb{R}_{+}$ with properties \eqref{1.1} contains functions that cannot be associated with any Muckenhoupt weights.

\section{Variational Statement of the Degenerate $p$-Laplace  Problem}
\label{Sec_2}

Let $\Omega$ be an open  bounded  subset of $\mathbb{R}^N$, $N\ge 1$, with a Lipschitz boundary $\partial\Omega$. Let $\r:\Omega\to\mathbb{R}_{+}$ be a weight functions satisfying conditions \eqref{1.1}.  
The Dirichlet boundary value problem that we deal with in this article can be stated as follows for smooth functions $u$:
\begin{gather}
	\label{2.1}
	-\Delta_p(\rho,u)+\alpha u= f\quad \text{ in }\quad \Omega,\\
	\label{2.2}
	y=0\quad\text{ on }\ \partial\Omega,
\end{gather}
where $\Delta_p(\rho,\cdot)$ is the generalized $p$-Laplacian, i.e.
$$
\Delta_p(\rho,u)=\div \left(\r(x)|\nabla u|^{p-2}\nabla u\right),\quad \text{where }\ |\nabla u|^{p-2}:=\left(\sum_{i=1}^N\left|\frac{\partial
	u}{\partial x_i}\right|^2\right)^{\frac{p-2}{2}},
$$
$p$ is a real number such that $2\le p<\infty$, $\alpha>0$, and $f\in L^\infty(\Omega)$ is a given function. 

The main properties of $-\Delta_p(\rho,u)$ are summarized in the following theorem.
\begin{theorem}
	\label{Th 2.0}
	For an arbitrary weight function $\r:\Omega\to\mathbb{R}_{+}$ with properties \eqref{1.1}, 
	\begin{enumerate}
		\item[(a)] $-\Delta_p(\rho,u): W^{1,p}_\r(\Omega)\rightarrow W^{-1,q}_\r(\Omega)$ is uniformly continuous on bounded sets, where $W^{-1,q}_\r(\Omega)$ with $q=p/(p-1)$ stands for the dual space to $W^{1,p}_\r(\Omega)$;
		\item[(b)] $-\Delta_p(\rho,u): W^{1,p}_\r(\Omega)\rightarrow W^{-1,q}_\r(\Omega)$ is semi-continuous in the sense that the function $t\mapsto \left<-\Delta_p(\rho,u+ty),w\right>_{W^{-1,q}_\r(\Omega);W^{1,p}_\r(\Omega)}$ is continuous for all $u,y,w\in W^{1,p}_\r(\Omega)$;
		\item[(c)] $-\Delta_p(\rho,u): W^{1,p}_\r(\Omega)\rightarrow W^{-1,q}_\r(\Omega)$ is monotone.
	\end{enumerate}
\end{theorem}
\begin{proof}
	(a) Let $B$ be a bounded subset of $W^{1,p}_\r(\Omega)$, i.e., there exists $M>0$ such that $\|u\|_{W^{1,p}_\r(\Omega)}\le M$ if $u\in B$. Then for $u,v\in B$, by H\"{o}lder inequality, we have
	\begin{align*}
		\|-\Delta_p(\rho,u)&+\Delta_p(\rho,v)\|_{W^{-1,q}_\r(\Omega)}=\sup_{\|\varphi\|_{W^{1,p}_\r(\Omega)}=1}\int_\Omega \left(|\nabla^\r u|^{p - 2}\nabla^\r u - |\nabla^\r v|^{p - 2}\nabla^\r v, \nabla^\r\varphi\right)\,dx\\
		&\le C_p \sup_{\|\varphi\|_{W^{1,p}_\r(\Omega)}=1} \int_\Omega \left(|\nabla^\r u|^{p - 2}+|\nabla^\r v|^{p - 2}\right) |\nabla^\r u-\nabla^\r v| |\nabla^\r\varphi|\,dx\\
		&\le 2 C_p M^{p-2} \|\nabla^\r u-\nabla^\r v\|_{L^p(\Omega;\R)}\le 2 C_p M^{p-2} \|u-v\|_{W^{1,p}_\r(\Omega)}.
	\end{align*}
	
	(b) To prove this property, it is enough to notice that
	\begin{multline*}
		\theta(t):=|\xi+t\eta|^{p-2}(\xi+t\eta)=\left||\xi|^2+t^2|\eta|^2+2(\xi,\eta)\right|^{(p-2)/2}(\xi+t\eta)\\
		=|\xi|^{p-2} \left|1+z\right|^{(p-2)/2}(\xi+t\eta),\quad\forall\,\xi,\eta\in\R, \xi\ne 0,
	\end{multline*}
	where $z=\frac{t^2|\eta|^2+2t(\xi,\eta)}{|\xi|^2}$, is continuous. 
	
	(c) The monotonicity property immediately follows from the well-know inequality
	\begin{equation}
		\label{2.0}
		\left(|\xi|^{p-2}\xi-|\eta|^{p-2}\eta,\xi-\eta\right)\ge C_p|\xi-\eta|^p,\quad \forall\,\xi,\eta\in\R,\quad \forall\,p\ge 2.
	\end{equation}
\end{proof}
However, as for the coercivity of this operator, its fulfillment is not evident. Therefore, the solvability issues for the problem \eqref{2.1}--\eqref{2.2} require a special consideration. 

We begin with the following concept.
\begin{definition}
	\label{Def 2.2}
	We say that a function $u\in W^{1,2}_\r(\Omega)$ is a variational solution of the problem \eqref{2.1}--\eqref{2.2}, if 
	\begin{equation}
		\label{2.3}
		\int_\Omega |\nabla^\r u|^{p - 2}(\nabla^\r u,\r^{1/p}\nabla\varphi)\, dx+\alpha\int_\Omega u\varphi\,dx = \int_\Omega f\varphi\, dx,\quad\forall\,\varphi\in C^\infty_0(\Omega).
	\end{equation}
\end{definition}
Since the set $C^\infty_0(\Omega)$ is dense in $W^{1,p}_\r(\Omega)$, the integral identity \eqref{2.3} can be extended by continuity to the test functions $\varphi\in W^{1,p}_\r(\Omega)$. Then, due to Lemma~\ref{Lemma 1.4},  a function $u\in W^{1,p}_\r(\Omega)$ is a variational solution of the problem \eqref{2.1}--\eqref{2.2}, if 
\begin{equation}
	\label{2.4}
	\int_\Omega |\nabla^\r u|^{p - 2}(\nabla^\r u,\nabla^\r\varphi)\, dx+\alpha\int_\Omega u\varphi\,dx = \int_\Omega f\varphi\, dx,\quad\forall\,\varphi\in W^{1,p}_\r(\Omega).
\end{equation}
Setting $\varphi=u$, we arrive at the energy equality
\begin{equation}
	\label{2.5}
	\int_\Omega |\nabla^\r u|^p\, dx+\alpha\int_\Omega u^2\,dx = \int_\Omega fu\, dx.
\end{equation}
From this we deduce the following a priori estimates
\begin{align*}
	\|u\|_{L^2(\Omega)}&\le \frac{|\Omega|^{1/2}}{\alpha}\|f\|_{L^\infty(\Omega)},\qquad
	\|\nabla^\r u|^p_{L^p(\Omega;\R)}\le \frac{|\Omega|}{\alpha}\|f\|^2_{L^\infty(\Omega)}.
\end{align*}

Before proceeding further with the existence issues of variational solutions to the problem \eqref{2.4}, we would like to emphasize the specific of this problem. With that in  mind, we give the example of the weak solution $u\in W^{1,p}_\r(\Omega)$ to \eqref{2.4} such that $u\not\in W^{1,1}_0(\Omega)$.

\begin{example}
	\label{Ex 2.5}
	Let $p=2$ and $\Omega=B_1(0)\subset\R$ be a unit ball centered at the origin. For positive and sufficiently small value $\kappa$ such that $\kappa\in (0,\frac12)$, we define the function $\eta_1\in C^\infty(\overline{\Omega})$ as follows
	\begin{align*}
		\eta_1=0\ \text{ in }\ \overline{B}_{\kappa}(0)\quad&\text{and}\quad \eta_1=\sqrt{\kappa}\ \text{ in }\ \Omega\setminus B_{2\kappa}(0),\\ 0\le \eta_1\le\sqrt{\kappa}\ &\text{ in }\ \overline{B}_{2\kappa}(0)\setminus B_{\kappa}(0).
	\end{align*}	
	We set $\r(x)=\left(|x_1|+\eta_1(x)\right)^2$ for each $x\in \overline{\Omega}$. 
	Since $|x_1|+\eta_1\in W^{1,\infty}(\Omega)$, it follows that $\r^{1/2}\in W^{1,\infty}(\Omega)$ and $\Lambda= \{x_1=0\}\cap \overline{B}_\kappa(0)\}$.  Hence, the weight function $\r:\Omega\to\mathbb{R}_{+}$ satisfies properties \eqref{1.1}. 
	
	Let $\eta_2\in C^\infty_0(\Omega)$ with $\eta_2=1$ in $B_\kappa(0)$. We define the function $u:\Omega\to\mathbb{R}$ as follows 
	$$
	u(x)=H(x_1)\eta_2(x),\quad\text{ where }\  H(x_1)=\mathbf{1}_{\{x_1>0\}}.
	$$
	
	Let us show that $u\in W^{1,2}_\r(\Omega)$. To do so, we consider a sequence of smooth functions $\left\{H_\e\right\}_{{\e\to 0,}\atop{\e<\kappa}}\subset C^\infty([-1,1])$ such that $H_\e=H$ outside the set $\left\{x\in\Omega:|x_1|<\e\right\}$ and $|H^\prime_\e|\le C/\e$. Then setting $u_\e:=H_\e(x_1)\eta_2(x)$, we see that $u_\e\in C^\infty_0(\Omega)$ for each $\e>0$, and $u_\e\rightarrow u$ strongly in $L^2(\Omega)$. Since
	\begin{equation}
		\label{2.5a}
		\r^{1/2}\nabla u_\e= \r^{1/2} H_\e \nabla \eta_2 + \r^{1/2} \eta_2 H^\prime_\e e_1,
	\end{equation}
	it follows that $\r^{1/2} H_\e \nabla \eta_2\rightarrow \r^{1/2} H \nabla \eta_2$ strongly in $L^2(\Omega;\R)$, and
	\begin{align*}
		\|\r^{1/2} \eta_2 H^\prime_\e e_1\|^2_{L^2(\Omega;\R)}&=
		\int_\Omega \left(|x_1|+\eta_1\right)^2 \eta_2^2 \left(H^\prime_\e\right)^2\,dx\\
		&\le 2\|\eta_2\|^2_{L^\infty(\Omega)}\frac{C^2}{\e^2} \int_{\{|x_1|<\e\}} x_1^2\,dx +2\int_\Omega \eta^2_1  \eta_2^2 \left(H^\prime_\e\right)^2\,dx\\
		&=2\|\eta_2\|^2_{L^\infty(\Omega)}\frac{C^2}{\e^2} \int_{\{|x_1|<\e\}} x_1^2\,dx=\mathcal{O}(\e).
	\end{align*}
	Hence, the second term in \eqref{2.5a} tends to zero in $L^2(\Omega;\R)$ as $\e\to 0$. Then, by Lemma~\ref{Lemma 1.7}, we get: $u\in W^{1,2}_\r(\Omega)$ with $\nabla^\r u=\r^{1/2} H \nabla \eta_2$.
	
	As a result, we see that function $u(x)=H(x_1)\eta_2(x)$ has zero trace on $\partial\Omega$ and satisfies the integral identity  
	\[
	\int_\Omega \r(x) H(x_1)(\nabla \eta_2(x),\nabla \varphi(x))\,dx+\alpha \int_\Omega H(x_1)\eta_2(x)\varphi(x)\,dx=\int_\Omega f\varphi\,dx
	\]
	with 
	\[
	f=H(x_1)\left[\alpha \eta_2-\left(\nabla\r,\nabla \eta_2\right)-\r\Delta\eta_2\right]\in L^\infty(\Omega).
	\]
	Hence, $u\in W^{1,2}_\r(\Omega)$ is a weak variational solution of the problem \eqref{2.1}--\eqref{2.2} with the given function $f$. 
	
	At the same time, direct calculations show that the distributional gradient of $u(x)=H(x_1)\eta_2(x)$ is
	\[
	Du= H(x_1) \nabla\eta_2 \mathcal{L}^N + \eta_2(0,x^\prime) e_1 \mathcal{H}^{N-1}(\{x_1=0\}),
	\]
	and it has a nonzero singular part. Thus, $u\not\in W^{1,1}(\Omega)$, and   the representation $\nabla^\r u=\r^{1/2} Du$  with the distributional gradient on $\Omega$ fails in this case.
\end{example}


\section{Existence Issues}
\label{Sec_2a} 

We associate with the problem \eqref{2.4} the following energy functional
\begin{equation}
	\label{2.6}
	J(u)=\frac{1}{p}\int_\Omega |\nabla^\r u|^p\, dx+\frac{\alpha}{2}\int_\Omega u^2\,dx - \int_\Omega fu\, dx
\end{equation} 
\begin{proposition}
	\label{Prop 2.6}
	The energy functional $J:W^{1,p}_\r(\Omega)\to\mathbb{R}$ is strictly convex, lower semi-continuous with respect to the weak convergence in $W^{1,p}_\r(\Omega)$, and G\^{a}teaux differentiable with
	\begin{equation}
		\label{2.7}
		J^\prime_G[u](\varphi)=\int_\Omega |\nabla^\r u|^{p - 2}(\nabla^\r u,\nabla^\r\varphi)\, dx+\int_\Omega \left(\alpha u-f\right)\varphi\,dx.
	\end{equation}
\end{proposition}
\begin{proof}
	In view of the continuity of the embedding $W^{1,p}_\r(\Omega)\hookrightarrow L^2(\Omega)$ and the quadratic term $\frac{\alpha}{2}\int_\Omega u^2\,dx$, the energy functional $J$ is finite, strictly convex, and continuous on $W^{1,p}_\r(\Omega)$. Hence, $J$ is weakly lower semi-continuous by Mazur's theorem. Its G\^{a}teaux differentiability and representation \eqref{2.7} are immediate.
\end{proof}

It is worth to note that the standard coercivity property for the energy functional $J$, i.e.,
\[
\lim_{\|u\|_{W^{1,p}_\r(\Omega)}\to\infty}
\frac{J(u)}{\|u\|_{W^{1,p}_\r(\Omega)}}=\infty,
\]
is not evident for $p>2$ because of the quadratic term in \eqref{2.6}  and the fact that the Poincare inequality $\|u\|_{L^p(\Omega)}\le C \|\nabla^\r u\|_{L^p(\Omega;\R)}$ is not available  without further additional assumptions on $\rho$.  So, the classical direct method in the Calculus of Variations can not be applied to the existence issue for
\begin{equation}
	\label{2.8}
	\inf_{u\in W^{1,p}_\r(\Omega)} J(u).
\end{equation}
With that in mind, we make use of the truncation arguments to prove the existence of minimizers for the problem \eqref{2.8}.

\begin{proposition}
	\label{Prop 2.8}
	Let $\r:\Omega\to\mathbb{R}_{+}$ be a weight functions satisfying conditions \eqref{1.1}.  Then minimization problem \eqref{2.8} has a unique minimizer.
\end{proposition}
\begin{proof}
	Let $u$ be an arbitrary element of $W^{1,p}_\r(\Omega)$. Setting $K=\alpha^{-1}\|f\|_{L^\infty(\Omega)}$, we see that $T_Ku\in W^{1,p}_\r(\Omega)$ by Lemma~\ref{Lemma 1.8}. Since the function $h(s)=\frac{\alpha}{2} s^2-f(x) s$ is convex with respect to $s$ and its unique minimizer $s^\ast=\alpha^{-1}f(x)$ satisfies restrictions $-K\le s^\ast\le K$ for a.a $x\in\Omega$, it follows that $h(T_Ku)\le h(u)$ in $\Omega$.   Hence,
	\begin{equation}
		\label{2.9}
		J(T_K u)=\frac{1}{p}\int_\Omega |\nabla^\r T_K u|^p\, dx+ h(T_K u)\le J(u),\quad\forall\, u\in W^{1,p}_\r(\Omega),
	\end{equation}
	because  $\|T_Ku\|_{W^{1,p}_\r(\Omega)}\le \|u\|_{W^{1,p}_\r(\Omega)}$ by Lemma~\ref{Lemma 1.8}.
	
	Taking into account that
	\begin{align}
		\notag
		h(u) &= \frac{\alpha}{2} \int_\Omega u^2\,dx - \int_\Omega fu\,dx\\
		\notag
		&\ge \frac{\alpha}{2} \|u\|^2_{L^2(\Omega)}-\|f\|_{L^\infty(\Omega)}|\Omega|^{1/2}\|u\|_{L^2(\Omega)}\\
		\label{2.10}
		&\ge \alpha\min_{s\in\mathbb{R}}\left[	\frac{1}{2} s^2- \alpha^{-1}\|f\|_{L^\infty(\Omega)}|\Omega|^{1/2} s\right]=-\frac{\alpha}{2} K^2|\Omega|,
	\end{align}
	we see that $m:=\inf_{u\in W^{1,p}_\r(\Omega)} J(u)>-\infty$. Hence, there exists a sequence 
	$\left\{ u_n\right\}_{n\in\N}$ such that
	\[
	\lim_{n\to\infty} J(u_n)= \inf_{u\in W^{1,p}_\r(\Omega)} J(u).
	\]
	Combining this property with \eqref{2.9}, we observe that the sequence of truncations $\left\{ T_K u_n\right\}_{n\in\N}$ is also minimizing. Its boundedness in $W^{1,p}_\r(\Omega)$ follows from the  estimates
	\begin{align*}
		\|T_K u_n\|_{L^p(\Omega)}&\le \|f\|_{L^\infty(\Omega)}|\Omega|^{1/p}\quad \text{by definition of $T_K$},\\
		\frac{1}{p}\|\nabla^\r T_K u_n\|^p_{L^p(\Omega;\R)}&\stackrel{\text{by \eqref{2.10}}}{\le} \frac{1}{p}\|\nabla^\r u_n\|^p_{L^p(\Omega;\R)}+\frac{\alpha}{2} \int_\Omega u_n^2\,dx - \int_\Omega fu_n\,dx + \frac{\alpha}{2} K^2|\Omega|\\
		&\le J(T_K u_n)+\alpha K^2|\Omega|.
	\end{align*}
	Hence, up to a subsequence, we can suppose that there exists an element $u_\ast\in W^{1,p}_\r(\Omega)$ such that
	$T_K u_n\rightharpoonup u_\ast$ weakly in $W^{1,p}_\r(\Omega)$. Then the weak lower semi-continuity  of the energy functional $J$ implies that 
	\[
	\inf_{u\in W^{1,p}_\r(\Omega)} J(u)=\lim_{n\to\infty} J(T_K u_n)\ge  J(u_\ast),
	\]
	i.e. $u_\ast$ is a minimizer to the problem \eqref{2.8}. It remains to note that the strict convexity of $J$ gives uniqueness of the minimizer. Hence, each subsequence of $\left\{ T_K u_n\right\}_{n\in\N}$ has the same weak limit in $W^{1,p}_\r(\Omega)$, i.e. we have the weak convergence $T_K u_n\rightharpoonup u_\ast$ in $W^{1,p}_\r(\Omega)$ for the entire minimizing sequence.
\end{proof}

If $u_\ast \in W^{1,p}_\r(\Omega)$ is a unique minimizer to the problem \eqref{2.8}, then 
\[
J^\prime_G[u_\ast](\varphi)=0\quad\forall\,\varphi\in W^{1,p}_\r(\Omega)
\]
by Proposition~\ref{Prop 2.6}. Since this relation is identical to \eqref{2.4}, it follows that $u_\ast$ is a variational solution of the problem \eqref{2.1}--\eqref{2.2} in the sense of Definition~\ref{Def 2.2}. Assuming that the problem \eqref{2.1}--\eqref{2.2} admits two different variational solutions $u_1$ and $u_2$, we can proceed as follows. Substructing two identities, namely \eqref{2.4} written for $u_1$ and $u_2$, respectively, and testing each of them with $\varphi=u_1-u_2$, we obtain
\[
\int_\Omega (|\nabla^\r u_1|^{p - 2}\nabla^\r u_1 - |\nabla^\r u_2|^{p - 2}\nabla^\r u_2 ,\nabla^\r u_1- \nabla^\r u_2)\, dx+\alpha\int_\Omega |u_1- u_2|^2\,dx = 0.
\]
Since 
\[
\int_\Omega (|\nabla^\r u_1|^{p - 2}\nabla^\r u_1 - |\nabla^\r u_2|^{p - 2}\nabla^\r u_2 ,\nabla^\r u_1- \nabla^\r u_2)\, dx\ge C_p \int_\Omega |\nabla^\r u_1- \nabla^\r u_2)|^p\,dx
\]
by the monotonicity property of the $p$-Laplace operator, it follows that $\|u_1-u_2\|^2_{L^2(\Omega)}\le 0$. This leads to the following conclusion:
\begin{theorem}
	\label{Th 2.10}
	For each $f\in L^\infty(\Omega)$ and a weight function $\r:\Omega\to\mathbb{R}_{+}$ satisfying conditions \eqref{1.1}, the variational problem \eqref{2.4} has a unique solution in $W^{1,p}_\r(\Omega)$.
\end{theorem} 

As an obvious consequence of Proposition~\ref{Prop 2.8} aand Theorem~\ref{Th 2.10}, we have the following result.
\begin{corollary}
	\label{Col 2.10} If $u_\ast\in W^{1,p}_\r(\Omega)$ is a unique variational solution of \eqref{2.4}, then 
	\begin{equation}
		\label{2.11}
		|u_\ast(x)|\le K:=\alpha^{-1}\|f\|_{L^\infty(\Omega)}\quad\text{for a.e. }\ x\in\Omega.
	\end{equation}
\end{corollary}
\begin{proof}
	To prove this estimate directly, we can test the variational equality \eqref{2.4} with two functions: $\varphi=(u-K)^+$ and $\varphi (-u-K)^+$, and after apply Lemma~\ref{Lemma 1.8}. However, this result can be obtained using the following arguments. Both sequences $\left\{u_n\right\}_{n\in\N}$ and $\left\{ T_K u_n\right\}_{n\in\N}$ are minimizing to the minimization problem \eqref{2.8}. By uniqueness of minimizer for \eqref{2.8}, it follows that these sequences have the same weak limit
	\[
	u_n\rightharpoonup u_\ast\quad\text{and}\quad
	T_K u_n\rightharpoonup u_\ast\ \text{weakly in }\ W^{1,p}_\r(\Omega).
	\]
	Using the fact that  $J(T_K u_\ast)\le J(u_\ast)$ (see the proof of Proposition~\ref{Prop 2.8}), we get $u_\ast=T_Ku_\ast$, i.e.  $|u_\ast(x)|\le K$ a.e. in $\Omega$.
\end{proof} 

To end this section, we make use of a couple of technical results.
\begin{proposition}
	\label{Prop 2.11}
	Let $u_1, u_2\in W^{1,p}_\r(\Omega)$ be two functions such that
	\begin{equation}
		\label{2.12}
		-\Delta_p(\rho,u_1)+\alpha u_1\le -\Delta_p(\rho,u_2)+\alpha u_2\quad\text{in the weak sense in $\Omega$}.
	\end{equation}
	Then $u_1\le u_2$ a.e. in $\Omega$.
\end{proposition}
\begin{proof}
	Since $(u_1-u_2)^+\in W^{1,p}_\r(\Omega)$ by Lemma~\ref{Lemma 1.8}, we take as the test function in \eqref{2.4} $\varphi=(u_1-u_2)^+$. Then \eqref{2.12} leads to the following inequality
	\begin{multline*}
		\int_{u_1>u_2} \left(|\nabla^\r u_1|^{p - 2}\nabla^\r u_1 - |\nabla^\r u_2|^{p - 2}\nabla^\r u_2, \nabla^\r u_1-\nabla^\r u_2\right)\,dx\\+\alpha \int_{u_1>u_2} (u_1-u_2)^2\,dx\le 0.
	\end{multline*}
	Then $\mathcal{L}^N\left\{x\in\Omega:u_1(x)>u_2(x)\right\}=0$ by \eqref{2.0}.
\end{proof}

\begin{proposition}
	\label{Prop 2.12}
	Let $u_\ast\in W^{1,p}_\r(\Omega)$ be a unique variational solution of \eqref{2.4}. Then, for each $c>0$, $u_\ast\in W^{1,p}(U_c)$ and it satisfies the local variational solution
	\[
	\int_{U_c} \rho|\nabla u_\ast|^{p - 2}(\nabla u_\ast,\nabla\varphi)\, dx+\alpha\int_{U_c} u_\ast\varphi\,dx = \int_{U_c} f\varphi\, dx,\quad\forall\,\varphi\in C^\infty_0(U_c).
	\]
\end{proposition}
\begin{proof}
	By Lemma~\ref{Lemma 1.7}, for each $\varphi\in C^\infty_0(U_c)\subset W^{1,p}_0(\Omega)$, we have $\nabla^\r\varphi=\r^{1/p}\nabla\varphi$, which vanish outside $\mathrm{supp}\,\varphi\subset U_c$. Then the announced local equality and inclusion $u_\ast\in W^{1,p}(U_c)$ immediately follow  from Lemma~\ref{Lemma 1.7}, identity \eqref{2.3}, and the fact that
	\begin{align*}
		|\nabla^\r u_\ast|^{p - 2}(\nabla^\r u_\ast,\r^{1/p}\nabla\varphi)&=
		\r^{\frac{p-2}{p}}  \r^{\frac{1}{p}} \r^{\frac{1}{p}}
		|\nabla  u_\ast|^{p - 2}(\nabla  u_\ast,\ \nabla\varphi)\\
		&=
		\rho|\nabla u_\ast|^{p - 2}(\nabla u_\ast,\nabla\varphi)\quad\text{a.e. in }\ U_c.		
	\end{align*}
\end{proof}

\section{On the Local H\"{o}lder Regularity of the Gradient of Weak Solution}
\label{Sec_3}

Let $\Omega$ be an open  bounded  subset of $\mathbb{R}^N$, $N\ge 1$, with $\partial\Omega\in C^{2,\delta}$ for some $\delta\in (0,1)$. We begin with the following result that can be considered as a special case of the interior $C^{1,\beta}(\Omega)$ theory for degenerate equations (for the details we refer to Libermann \cite{Lie91} and also to DiBenedetto \cite{DiB83} and Tolksdorf \cite{Tol84}).
\begin{theorem}
	\label{Th 3.1}
	Let $B=B_R(x_0)\subset\R$ be an open ball, let $1<p<\infty$ and $\lambda\in (0,1)$ be given values, and let $a:\overline B\rightarrow [\lambda,\lambda^{-1}]$ be a Lipschitz continuous function, i.e. $a\in C^{0,1}(\overline B)$.  If  $v\in W^{1,p}(B)$ is a solution of the variational problem
	\[
	\int_B a\,|\nabla v|^{p-2}(\nabla v,\nabla\varphi)\,dx=\int_B g\,\varphi\,dx\qquad\forall\,\varphi\in C_0^\infty(B),
	\]
	with $g\in L^\infty(B)$, then $\nabla v$ has a representative in $C^{0,\beta}(\overline{B(x_0,R/2)};\R)$, and
	\[
	\|\nabla v\|_{C^{0,\beta}(\overline{B(x_0,R/2)};\R)}\le C,
	\]
	where $\beta\in(0,1)$ and $C>0$ depend only on $N$, $p$, $\lambda$, $\|a\|_{C^{0,1}(\overline B)}$, $\|g\|_{L^\infty(B)}$, $\|v\|_{W^{1,p}(B)}$, and $R$.
\end{theorem}

In fact, this result has been proven by Libermann in \cite{Lie91} for the case of a H\"{o}lder continuous function $a(x)$. Therefore, its Lipschitz continuity can be treated as a particular case.

Our main concern in this section is to establish the following properties of the weak solutions to the problem \eqref{2.4}.

\begin{theorem}
	\label{Th 3.2}
	Let $\gamma>0$ be a given value such that $M=\overline{\O\setminus\O^\gamma}\ne\emptyset$. Let $u\in W^{1,p}_\r(\Omega)$ be a variational solution of the problem \eqref{2.1}--\eqref{2.2} in the sense of Definition~\ref{Def 2.2}. Then
	\begin{enumerate}
		\item[(j)] $u\in W^{1,p}_{loc}(U_{\gamma/2})$ and the distributional gradient $\nabla u$ of $u$ on $U_{\gamma/2}$ has a representative that is continuous on $U_{\gamma/2}$, and $\nabla^\r u=\rho^{1/p}\nabla u$ a.e.\ in $U_{\gamma/2}$;
		
		\item[(jj)] There exist $\mu\in (0,1)$ and $C>0$ such that
		\begin{equation}
			\label{3.2}
			\|\nabla u\|_{C^{0,\mu}(K)}:=\sup_{x\in K}|\nabla u(x)|+\sup_{x,y\in K,\,x\neq y}\frac{|\nabla u(x)-\nabla u(y)|}{|x-y|^\mu}\le C,
		\end{equation}	
		where $\mu$ and $C$ depend only on	
		$N$, $p$, $\gamma$,  $\|\rho\|_{W^{1,\infty}(\Omega)}$, $K:=\alpha^{-1}\|f\|_{L^\infty(\Omega)}$, $\mathrm{diam}\,\Omega$ and
		\begin{equation}
			\label{3.2a}
			r_0:=\min\Big\{\kappa,\ \frac{\gamma}{2L}\Big\}\quad\text{and}\quad r_0:=\kappa,\ \text{ if } L=0.
		\end{equation}
		Here, $L$ stands for the Lipschitz constant for $\r\in C^{0,1}(\overline{\Omega})$.
	\end{enumerate} 
\end{theorem}
\begin{proof}
	We begin with the proof that
	\begin{equation}
		\label{3.3}
		B_{r_0}(x)\subset U_{\gamma/2},\quad \forall\, x\in M,
	\end{equation}
	where the radius $r_0$ is given by \eqref{3.2a}. Indeed, it is clear that $B_{d(x)}(x)\subset\Omega$ with $d(x)=\mathrm{dist}\,(x,\partial\Omega)$ for each $x\in\Omega$. Moreover, by definition of the set $\Omega^\gamma$, we  deduce: if $x\in \Omega\setminus\Omega^{\gamma}$ then $\rho(x)>\gamma$. Hence, by continuity of $\rho$, it follows that for every $x\in M=\overline{\Omega\setminus\Omega^\gamma}$, we have $\rho(x)\ge\gamma$. Therefore, $M$ is a closed and bounded set, i.e. $M$ is compact in $\R$. Let $x$ be an arbitrary point of $M$. Since $r_0\le\kappa\le d(x)$, it follows that $B_{r_0}(x)\subset\Omega$ and by the Lipschitz continuity of $\r$, we have 
	\[
	\r(x)\ge \gamma-L|z-x|>\gamma-L r_0\ge \frac{\gamma}{2},\quad\forall\,z\in B_{r_0}(x).
	\] 
	From this inclusion \eqref{3.3} follows.
	
	Since inclusion \eqref{3.3} does not depend on a position of the ball $B_{r_0}(x)$ in $M$, it follows from Lemma~\ref{Lemma 1.7} that $\nabla^\r u=\r^{1/p}\nabla u$ a.e. in $U_{\gamma/2}$. Moreover, as follows from \eqref{2.11}, the variational solution $u\in W^{1,p}_\r(\Omega)$ is subjected to the estimate $\|u\|_{L^\infty(\Omega)}\le K=\alpha^{-1}\|f\|_{L^\infty(\Omega)}$. Then the energy equality \eqref{2.5} implies that 
	\[
	\|\nabla^\r u\|^p_{L^p(\Omega;\R)}+\alpha\|u\|^2_{L^2(\Omega)}=\int_\Omega f u\,dx\le \alpha^{-1}|\Omega| \|f\|^2_{L^\infty(\Omega)}.
	\]
	Hence, for each ball $B\subset U_{\gamma/2}$, we have: $u\in W^{1,p}(B)$ with
	\[
	\begin{split}
		\|u\|_{L^p(B)|}&\le \alpha^{-1}|\Omega|^{1/p}\|f\|_{L^\infty(\Omega)},\\
		\|\nabla u\|^p_{L^p(B;\R)}&\le\frac{2}{\gamma}\|\nabla^\r u\|u\|^p_{L^p(\Omega;\R)}\le \frac{2|\Omega| \|f\|^2_{L^\infty(\Omega)}}{\alpha\gamma}.
	\end{split}
	\]
	
	It is easy to see now that all assumptions of Theorem~\ref{Th 3.1} hold with an arbitrary $x_0\in M$, $R=r_0$, $a=\r|_{B_{r_0}(x_0)}$, $\lambda=\min\left\{\gamma/2, \|\rho\|^{-1}_{L^\infty(\Omega)}\right\}$, and $\|g\|_{L^\infty(\Omega)}\le 2\alpha^{-1}\|f\|_{L^\infty(\Omega)}$, where $g=f-u$. Hence, there are $\beta\in (0,1)$ and $C_1>0$, depending on the quantities listed in (jj), such that
	\begin{equation}
		\label{3.4}
		\sup_{x\in B_{r_0/2}(x_0)}|\nabla u(x)|+\sup_{ 
			x,y\in B_{r_0/2}(x_0),\ x\ne y
		} \frac{|\nabla u(x)-\nabla u(y)|}{|x-y|^\beta}\le C_1.
	\end{equation}
	From this it follows that the distributional gradient $\nabla u$ of $u$ on $B_{r_0/2}(x_0)$ has a representative that is continuous on $B_{r_0/2}(x_0)$, and $\nabla^\r u=\rho^{1/p}\nabla u$ a.e.\ in $B_{r_0/2}(x_0)$. Since $x_0\in M$ has been chosen arbitrary and the set $U_{\gamma/2}$ is open, it follows that a continuous representation of $\nabla u$ holds on any ball $B_r(x)\subset U_{\gamma/2}$. Moreover, such representatives coincide a.e. on the intersection of balls. 
	Thus, we can define a continuous representation of $\nabla u$ on the entire set $U_{\gamma/2}$. Furthermore, letting $x,y\in M$, $x\ne y$, we see that:
	\begin{itemize}
		\item If $|x-y|<r_0/2$, then $x,y\in B_{r_0/2}(x)$, and \eqref{3.4} with $x_0=x$ implies that
		\[
		|\nabla u(x)-\nabla u(y)|\le C_1|x-y|^\beta;
		\] 
		\item If $|x-y|\ge r_0/2$, then $|\nabla u(x)-\nabla u(y)|\le 2C_1\le 2C_1 (2/r_0)^\beta |x-y|^\beta$.
	\end{itemize}
	Combining this fact with $\sup_{x\in M}|\nabla u|\le C_1$, we finally arrive at the estimate \eqref{3.2} with 
	$$
	C=C_1(1+2 (2/r_0)^\beta)\quad\text{and}\quad \mu=\beta.
	$$
\end{proof}


\end{document}